\documentclass[a4paper,11pt]{article}
\usepackage{amsmath, amsfonts, amscd, amssymb, amsthm, enumerate, xypic}

\def\bfB{\mathbf{B}}

\DeclareMathOperator{\id}{\operatorname{id}}

\DeclareMathOperator{\Mat}{\operatorname{M}}

\DeclareMathOperator{\Mata}{\operatorname{A}}
\DeclareMathOperator{\Mats}{\operatorname{S}}
\DeclareMathOperator{\Math}{\operatorname{H}}
\DeclareMathOperator{\End}{\operatorname{End}}

\DeclareMathOperator{\Diag}{\operatorname{Diag}}

\DeclareMathOperator{\GL}{\operatorname{GL}}
\DeclareMathOperator{\Ker}{\operatorname{Ker}}

\DeclareMathOperator{\Vect}{\operatorname{span}}
\DeclareMathOperator{\im}{\operatorname{Im}}
\DeclareMathOperator{\tr}{\operatorname{tr}}
\DeclareMathOperator{\trp}{\operatorname{trp}}
\DeclareMathOperator{\nrp}{\operatorname{nrp}}
\DeclareMathOperator{\pcp}{\operatorname{pcp}}

\DeclareMathOperator{\car}{\operatorname{char}}
\DeclareMathOperator{\Sp}{\operatorname{Sp}}
\DeclareMathOperator{\GSp}{\operatorname{GSp}}

\renewcommand{\setminus}{\smallsetminus}
\renewcommand{\epsilon}{\varepsilon}

\def\F{\mathbb{F}}
\def\K{\mathbb{K}}
\def\R{\mathbb{R}}
\def\C{\mathbb{C}}

\renewcommand{\L}{\mathbb{L}}

\def\calA{\mathcal{A}}

\def\calD{\mathcal{D}}

\def\calF{\mathcal{F}}

\def\calH{\mathcal{H}}

\def\calL{\mathcal{L}}

\def\calN{\mathcal{N}}

\def\calS{\mathcal{S}}

\def\lcro{\mathopen{[\![}}
\def\rcro{\mathclose{]\!]}}

\theoremstyle{definition}
\newtheorem{Def}{Definition}[section]

\theoremstyle{plain}
\newtheorem{theo}{Theorem}

\newtheorem{cor}[theo]{Corollary}
\newtheorem{lemma}[theo]{Lemma}
\newtheorem{claim}{Claim}

\theoremstyle{plain}

\theoremstyle{remark}
\newtheorem{Rems}{Remarks}[section]
\newtheorem{Rem}[Rems]{Remark}

\title{Spaces of diagonalisable endomorphisms of a symplectic space}
\author{Cl\'ement de Seguins Pazzis\footnote{Universit\'e de Versailles Saint-Quentin-en-Yvelines, Laboratoire de Math\'ematiques
de Versailles, 45 avenue des Etats-Unis, 78035 Versailles cedex, France}
\footnote{e-mail address: clement.de-seguins-pazzis@ac-versailles.fr}}

\begin{document}

\thispagestyle{plain}

\maketitle
\begin{abstract}
Let $(V,s)$ be a symplectic space of dimension $2n>0$ over an arbitrary field $\F$.
An endomorphism $u$ of $V$ is called $s$-alternating whenever $(x,y) \mapsto s(x,u(y))$ is an alternating form.

We show that every linear subspace of diagonalisable $s$-alternating endomorphisms has dimension at most $n^2$,
and we characterize the spaces that have dimension $n^2$. In particular, we prove that
subspaces of dimension $n^2$ of this kind exist if and only if every $n$-by-$n$ symmetric matrix with entries in $\F$ is diagonalisable over $\F$,
in which case these spaces form a single orbit under the action of the pseudosymplectic group of $s$,
and we also classify their orbits under the action of the symplectic group of $s$.

The proof involves recent deep results on the linear subspaces of $s$-alternating endomorphisms in which no element has a nonzero fixed vector.
\end{abstract}

\vskip 2mm
\noindent
\emph{AMS MSC:} 15A30, 11E39

\vskip 2mm
\noindent
\emph{Keywords:} affine space, rank, dimension, alternating forms, Hermitian forms


\section{Introduction}

Throughout, $\F$ denotes an arbitrary field with characteristic denoted by $\car(\F)$, and for $n \geq 1$ we denote by $\Mat_n(\F)$ the algebra of all $n$-by-$n$ matrices with entries in $\F$, by $\Mats_n(\F)$ its linear subspace of all symmetric matrices, and by $\Mata_n(\F)$ its linear subspace of all alternating matrices, i.e., skew-symmetric matrices with all diagonal entries equal to $0$ (an important precision for fields with characteristic $2$).

The topic of linear subspaces of matrices, or of linear operators, satisfying individual constraints on the elements can be traced back
to the determination of vector spaces of linear mappings with rank at most $1$ (folklore), the results of Dieudonn\'e \cite{Dieudonne} and Flanders \cite{Flanders} on spaces of matrices with bounded rank, as well as Gerstenhaber's theorem on spaces of nilpotent matrices \cite{Gerstenhaber}.
In the nineteen eighties, the topic has enjoyed a revival thanks to the works of Atkinson and Lloyd \cite{AtkinsonLloyd,AtkinsonLloydPrim}, Meshulam \cite{Meshulam}, and many more, and considerable improvements on their results have been obtained in the past two decades.

While most works on the topic concern bounds on the rank or limitations on the number or the nature of the eigenvalues, other properties
have been neglected, in particular diagonalisability and triangularizability. The reason for this relative lack of substantial
work on the topic probably comes from the dependence of the results on the ground field $\F$. For instance,
the field of reals has a completely different behavior than the one of complex numbers with respect to linear subspaces of diagonal matrices:
a famous theorem of Motzkin and Taussky \cite{MoTau2} states that every linear subspace of $\Mat_n(\C)$ in which all the matrices are diagonalisable
is conjugated to a subspace of the space of all $n \times n$ diagonal matrices, and in particular has dimension at most $n$,
and there is also a similar result for finite fields and Hilbertian fields of characteristic zero (see \cite{dSPdiagogeneral}); in sharp contrast,
over the field of real numbers the corresponding upper-bound for the dimension is $\dbinom{n+1}{2}$, and it is attained by the space of all symmetric
$n \times n$ matrices. Let us recall the following result from \cite{dSPSEVdiag1} (see also \cite{Dobovisek} and \cite{dSPSEVdiag2}),
where a subset of $\End(V)$, for a vector space $V$, is called \textbf{diagonalisable} when all its elements are diagonalisable
(beware that this does not mean that there is a basis in which the matrices of all the elements of the said subset are represented by diagonal matrices),
and likewise we say that a subset of $\Mat_n(\F)$ is diagonalisable when all its elements are diagonalisable.

\begin{theo}\label{theo:basic}
Let $S$ be a diagonalisable linear subspace of $\Mat_n(\F)$.
Then $\dim S \leq \dbinom{n+1}{2}$, and if equality occurs then $S$ is conjugated to $\Mats_n(\F)$.
\end{theo}

In particular, the greatest possible dimension for a diagonalisable linear subspace of $\Mat_n(\F)$
is $\dbinom{n+1}{2}$ if and only if every matrix of $\Mats_n(\F)$ is diagonalisable.
Clearly, if such a property holds then $\Mats_k(\F)$ is diagonalisable for all $k \in \lcro 1,n\rcro$.
In particular, it is well known that $\Mats_2(\F)$ is diagonalisable if and only if $\F$ is formally real
(i.e., a sum of finitely many squares in $\F$ is zero if and only if each summand is zero)
and Pythagorean (i.e., the sum of two squares in $\F$ is a square in $\F$),
but there is no known neat characterization of the fields for which $\Mats_n(\F)$ is diagonalisable, for a fixed given $n \geq 3$.
A classical theorem of Waterhouse \cite{Waterhouse} characterizes the fields over which all symmetric matrices (of arbitrary size)
are diagonalisable as the formally real fields that are the intersection of their real closures in a given algebraic closure.

Recent advances have been made regarding Theorem \ref{theo:basic}, as analogues have been found that
yield Hermitian matrices and quaternionic Hermitian matrices as solutions of related extremal problems:

\begin{theo}[Theorem 1.3 of \cite{dSPsemilin}]\label{theo:semilin}
Let $\mathbb{D}$ be a division ring with finite dimension $d$ over a central subfield $\F$, and let $n \geq 2$.
Let $S$ be an $\F$-linear subspace of $\mathbb{D}$ in which every matrix is diagonalisable over $\F$, meaning that
it is conjugated in the ring $\Mat_n(\mathbb{D})$ to a diagonal matrix with all entries in $\F$.
Then $\dim S \leq n+d \dbinom{n}{2}$. Moreover, if equality holds then $\F$ is formally real and Pythagorean,
$\Mats_n(\F)$ is diagonalisable (over $\F$), and one of the following three possibilities holds:
\begin{enumerate}[(i)]
\item $\mathbb{D}=\F$ and $S$ is conjugated to $\Mats_n(\F)$ (this is the situation of Theorem \ref{theo:basic});
\item $d=2$, the element $-1$ is a square in $\mathbb{D}$, and $S$ is conjugated to the space $\Math_n(\mathbb{D})$ of all Hermitian $n$-by-$n$ matrices for the nontrivial involution of the $\F$-algebra $\mathbb{D}$;
\item $d=4$, $\mathbb{D}$ is a quaternion algebra over $\F$ whose norm is square-valued in $\F$, and $S$ is conjugated to the space $\Math_n(\mathbb{D})$ of all quaternionic Hermitian $n$-by-$n$ matrices for the quaternionic conjugation as involution of the $\F$-algebra $\mathbb{D}$.
\end{enumerate}
\end{theo}

The aim of the present article is to solve the analogue problem in a slightly different setting.

Theorem \ref{theo:basic} is a matrix formulation for a statement on the diagonalisable linear subspaces of endomorphisms
(of a finite-dimensional vector space). Here, instead of considering plain endomorphism, we enrich the vector space $V$
with a symplectic form and consider only the so-called \emph{alternating} endomorphisms for this symplectic form.
Many results have been obtained recently in this setting. We refer the reader to \cite{dSPaffinesym}
for works on spaces of bounded rank operators, to \cite{dSPstructuredGerstenhaber1,dSPstructuredGerstenhaber2,dSPstructuredGerstenhaber3} for spaces of nilpotent operators,
and to the recent \cite{dSPlargeaffinealt} for spaces of operators with trivial spectrum, a weak form of nilpotence.

Throughout, all the vector spaces are assumed finite-dimensional unless specified otherwise.
We let $(V,s)$ be a pair consisting of a finite-dimensional vector space $V$ and of a symplectic form on $V$, that is
a bilinear form $s : V^2 \rightarrow \F$ which is alternating (i.e., $\forall x \in V, \; s(x,x)=0$)
and non-degenerate (i.e., $s(x,-) \neq 0$ for all $x \in V \setminus \{0\}$).
The dimension of $V$ is then even, and we denote it by $2n$.

An endomorphism $u$ of $V$ is called \textbf{$s$-alternating} when $\forall x \in V, \; s(x,u(x))=0$,
i.e., the bilinear form $(x,y) \mapsto s(x,u(y))$ is alternating. This notion is important because
$s$-alternating endomorphism naturally arise when representing an alternating form with respect to a symplectic form.
Such endomorphisms are also connected to $s$-selfadjoint endomorphisms: remember that for any endomorphism $u$ of $V$, there is a unique endomorphism
of $V$, called the $s$-adjoint of $u$ and denoted by $u^\star$, such that
$$\forall (x,y)\in V^2; \; s(x,u^\star(y))=s(u(x),y),$$
and it also satisfies the identity $\forall (x,y)\in V^2; \; s(u^\star(x),y)=s(x,u(y))$. The mapping $u \mapsto u^\star$
is then an involution of the $\F$-algebra $\End(V)$ (meaning that it is an antiautomorphism whose square is the identity).
It is easily seen that every $s$-alternating endomorphism is $s$-selfadjoint (i.e., equal to its $s$-adjoint), and
the converse holds if $\car(\F) \neq 2$, but fails if $\car(\F)=2$.

More generally, for a bilinear form $b : V^2 \rightarrow \F$ (neither symmetric nor alternating, in general), we
say that an endomorphism $u \in \End(V)$ is $b$-alternating when $\forall x \in V, \; b(x,u(x))=0$, and we denote by $\calA_b$
the set of all such endomorphisms. It is a linear subspace of $\End(V)$, and it can be shown that its dimension equals $\dbinom{2n}{2}=n(2n-1)$
if $b$ is nondegenerate, as this space is naturally isomorphic to $\calA^2(V)$, the space of all alternating bilinear forms on $V$.

Now, our problem can be clearly stated: what is the greatest possible dimension for a diagonalisable linear subspace of $\calA_s$?
Just like for the analogue problem in $\End(V)$, the solution depends in a critically way on the underlying field $\F$.
For example, by applying the Motzkin-Taussky theorem it is not difficult to prove that over any algebraically closed
fields with characteristic $0$, the greatest possible dimension is $n$,
and that there is exactly one such maximal subspace up to the action of the symplectic group $\Sp(s)$
(the group of all automorphisms $u$ of $V$ such that $\forall (x,y)\in V^2, \; s(u(x),u(y))=s(x,y)$). An explanation is given in the appendix to this article, 
as well as a generalization to a wider class of fields (including all finite fields and all number fields).
We are actually more interested in the greatest possible upper-bound when we let the field $\F$ vary,
with the case of real numbers in mind.

Let us give an explicit example of a (very) large diagonalisable linear subspace of $\calA_s$ when $\F=\R$.
Take a symplectic basis $\bfB=(e_1,\dots,e_n,f_1,\dots,f_n)$ of $(V,s)$, i.e., a basis of $V$ such that
$s(e_i,f_j)=\delta_{i,j}=-s(f_j,e_i)$ for all $(i,j)\in \lcro 1,n\rcro^2$, and $s$ vanishes at every other pair of vectors of the basis.
It is easily proved that the $s$-alternating endomorphisms are precisely the ones with matrix in $\bfB$
of the form
$$\begin{bmatrix}
A & C \\
B & A^T
\end{bmatrix} \quad \text{with}\quad A \in \Mat_n(\F) \quad \text{and} \quad (B,C) \in \Mata_n(\F)^2.$$
If $\F=\R$ we consider the subspace of $\calA_s$ that consists of all the endomorphisms that have their matrix in $\bfB$ of the form
$$\begin{bmatrix}
A & B^T \\
B & A^T
\end{bmatrix} \quad \text{with}\; (A,B)\in \Mats_n(\R) \times \Mata_n(\R).$$
All these matrices are real symmetric, and hence diagonalisable. And this space has dimension $\dbinom{n+1}{2}+\dbinom{n}{2}=n^2$.

Here is another viewpoint on this example: consider a complex vector space $U$ with dimension $2n$, equipped with a positive definite Hermitian
form $h$. The imaginary part $(x,y) \mapsto \im(h(x,y))$ is a symplectic form on $U$. We consider the real linear subspace $\calH_h \subseteq \End_\C(U)$
that consists of all the $h$-selfadjoint endomorphisms of the complex vector space $U$. By the spectral theorem, all the elements of $\calH_h$
are diagonalisable with real eigenvalues as endomorphisms of the $\C$-vector space $U$, and hence also as endomorphisms of the $\R$-vector space $U$. 
Besides $\calH_h$ is isomorphic to the real vector space $\Math_n(\C)$ of all $n$-by-$n$ Hermitian matrices,
which has dimension $n^2$. And finally every element $u$ of $\calH_h$ is $s$-alternating, because $h(x,u(x))\in \R$ for all $x \in V$.
Hence $\calH_h$, seen as a linear subspace of $\calA_s$ (which consists only of real-linear endomorphisms of $V$),
is diagonalisable and has dimension $n^2$. We invite the reader to connect this example to the above matrix formulation.

\subsection{Main results}

Now, let us state our main results. First of all, we discard symplectic spaces of dimension $2$ as they are very uninteresting: for such a space
$(V,s)$ we have $\calA_s=\F \id_V$, a $1$-dimensional diagonalisable vector space.

\begin{theo}\label{theo:majodim}
Let $(V,s)$ be a symplectic space with dimension $2n \geq 4$, and $S$ be a diagonalisable linear subspace of $\calA_s$.
Then $\dim S \leq n^2$.
\end{theo}

The second result is a generalization of the previous special example over the reals.
For this, given a separable quadratic extension $\F - \L$ with nonidentity involution $\sigma$, and given a
Hermitian form $h$ on an $\L$-vector space, we denote by $\calH_h$ the set of all endomorphisms $u$ of the $\L$-vector space $V$
that are $h$-Hermitian, i.e., $\forall (x,y) \in V^2, \; h(u(x),y)=h(x,u(y))$ (i.e., $(x,y) \mapsto h(x,u(y))$ is a Hermitian form).
It is noteworthy that $\calH_h$ is an $\F$-linear subspace of $\End_\L(V)$, and hence of $\End_\F(V)$.

\begin{theo}\label{theo:main}
Let $(V,s)$ be a symplectic space with dimension $2n \geq 4$.
Assume that $\Mats_n(\F)$ is diagonalisable, to the effect that $\car(\F) \neq 2$.
Let $\mathbb{L} \subseteq \End(V)$ be a quadratic extension of $\F$ in which $-1$ is a square, and let us view
$V$ as an $\mathbb{L}$-vector space.
Let $h$ be a Hermitian form $h$ on $V$ with Gram matrix $I_n$ in some basis, and with symplectic part\footnote{We refer to Section \ref{section:examples} for a detailed explanation of
what we mean by a symplectic part of $h$, but the reader must beware that a Hermitian form has several symplectic parts in our terminology,
and they are scalar multiples of one another.} $s$.
Then $\calH_h$ is a diagonalisable linear subspace of $\calA_s$ with dimension $n^2$.

Conversely, every diagonalisable linear subspace $S$ of $\calA_s$ with dimension $n^2$ is of the above form
for a pair $(\mathbb{L},h)$, where $\mathbb{L}$ is uniquely determined, and $h$ is uniquely determined up to multiplication with a nonzero scalar,
and in fact $\mathbb{L}$ is the centralizer of $S$ in $\End_\F(V)$.
\end{theo}

The last theorem explores a necessary and sufficient condition for the existence of a linear subspace of $\calA_s$ with dimension $n^2$ and in which every element is diagonalisable,
as well as the orbits of those subspaces under some group actions. Here, there two competing natural groups:
\begin{enumerate}[(i)]
\item The symplectic group $\Sp(s)$ of $s$, consisting of all the automorphisms $\varphi$ of the vector space $V$ such that
$\varphi^\star=\varphi^{-1}$, or equivalently $\forall (x,y)\in V^2, \; s(\varphi(x),\varphi(y))=s(x,y)$.
\item The pseudosymplectic group $\GSp(s)$ of $s$, consisting of all the automorphisms $\varphi$ of the vector space $V$ for which there exists a nonzero
scalar $\alpha$ such that $\varphi \varphi^\star=\alpha \id_V$.
\end{enumerate}
It is known, and a rather easy exercise, that the elements of $\GSp(s)$ are also the automorphisms $\varphi \in \GL(V)$ such that the inner automorphism
$u \mapsto \varphi u \varphi^{-1}$ of $\End(V)$ leaves $\calA_s$ invariant, and hence it is the more natural group to consider here.

\begin{theo}\label{theo:typefield}
Let $(V,s)$ be a symplectic space with dimension $2n \geq 4$.
The following conditions are equivalent:
\begin{enumerate}[(i)]
\item There exists a diagonalisable linear subspace of $\calA_s$ with dimension $n^2$.
\item Every matrix in $\Mats_n(\F)$ is diagonalisable.
\end{enumerate}
\end{theo}

\begin{theo}\label{theo:groupaction}
Let $(V,s)$ be a symplectic space with dimension $2n \geq 4$. Assume that every matrix in $\Mats_n(\F)$ is diagonalisable.
Then:
\begin{enumerate}[(a)]
\item The diagonalisable linear subspaces of $\calA_s$ with dimension $n^2$ form a single orbit under the action of the
pseudosymplectic group $\GSp(s)$.
\item Their orbits under the action of $\Sp(s)$ are in one-to-one correspondence with the cosets in the quotient group
$\F^\times/\{\pm \alpha^2 \mid \alpha \in \F^\times\}$.
\end{enumerate}
\end{theo}

Note the striking similarity between these results and point (ii) in Theorem \ref{theo:semilin}.
In both cases, each solution is the space of all Hermitian endomorphisms for some Hermitian form on the space under consideration.
There is however a difference: in Theorem \ref{theo:semilin}, the quadratic extension is a given, whereas in the above theorem the starting point is the
symplectic form, and there is \emph{a priori} no relevant quadratic extension of the base field $\F$.

\subsection{Strategy of proof}

The proof of the previous theorems will follow a strategy that has been discovered in \cite{dSPSEVdiag2} to deal with the analogue problem
in spaces of plain endomorphisms. First of all, by intersecting a diagonalisable space with a large subspace of nilpotent
elements of $\calA_s$, it is not difficult to find the upper bound $n^2$ in Theorem \ref{theo:majodim}.

The first statement in Theorem \ref{theo:main} is obtained with a classical argument of reducing Hermitian matrices to symmetric matrices.
The truly difficult result is the converse statement in Theorem \ref{theo:main}, and we have no elementary proof of it. Instead, we will follow the main idea of
\cite{dSPSEVdiag2}, by connecting the diagonalisable spaces that have the largest possible dimension to so-called \emph{trivial spectrum} spaces of endomorphisms.
Theorem \ref{theo:semilin} is a recent offspring of this method, and here we will take advantage of the recent classification of trivial spectrum subspaces of $\calA_s$
with the largest possible dimension \cite{dSPlargeaffinealt}. Here, it is more difficult than in \cite{dSPSEVdiag2} and \cite{dSPsemilin} to use this classification, but the overall structure of the proof is largely similar. One difficulty here is that the classification of trivial spectrum subspaces of $\calA_s$ only works when the cardinality of $\F$ is large enough, and the trace-duality argument works best when $\F$ does not have characteristic $2$ (although it can be adapted to more general fields). Fortunately,
with a subtle induction argument (which was already used in \cite{dSPSEVdiag2} to avoid fields with $2$ elements, and in
\cite{dSPsemilin} to avoid fields with low cardinality or positive characteristic), we will be able to discard these problematic cases.

The remainder of the article is structured as follows. Section \ref{section:review} is devoted to a review of recent results on trivial spectrum subspaces of $\calA_s$,
and in particular the irreducible ones with the largest possible dimension, provided that the cardinality of $\F$ is large enough.
In the very short Section \ref{section:majodim}, we give a quick proof of Theorem \ref{theo:majodim}.
Section \ref{section:examples} features a deeper study of the examples of spaces with large dimension,
and contains a proof of the implication (ii) $\Rightarrow$ (i) in Theorem \ref{theo:typefield}.

The proof of the converse statement in Theorem \ref{theo:main} extends from Section \ref{section:n=4}, which deals with the special case of $4$-dimensional symplectic spaces,
to Section \ref{section:uniquenessL}. As a consequence, we obtain the implication (i) $\Rightarrow$ (ii) in Theorem \ref{theo:typefield}
(which is explained towards the end of Section \ref{section:finishproof}).
Section \ref{section:groupaction} is devoted to the proof of Theorem \ref{theo:groupaction}, which relies upon some intermediate results of the proof of Theorem \ref{theo:main}.

The appendix contains a discussion of the situation of what we call the Motzkin-Taussky fields, i.e., the fields over each every
linear subspace of diagonalisable endomorphisms is simultaneously diagonalisable.

\section{A review of trivial spectrum subspaces}\label{section:review}

\subsection{Definition}

\begin{Def}
A subset $S$ of $\End(V)$ has \textbf{trivial spectrum} when none of its elements has a nonzero eigenvalue in $\F$.

A subset $S$ of $\End(V)$ is called \textbf{irreducible} when no nontrivial linear subspace of $V$
is invariant under all the elements of $S$.
\end{Def}

\subsection{The classification of irreducible trivial spectrum subspaces}

Let us first recall the following theorem from \cite{dSPlargeaffinealt}:

\begin{theo}\label{theo:trivialspectrummajo}
Let $(V,s)$ be a symplectic space with dimension $2n >0$. If $|\F| \geq 2n-1$
then the greatest possible dimension for a trivial spectrum subspace of $\calA_s$ is $n(n-1)$.
When a trivial spectrum subspace of $\calA_s$ has dimension $n(n-1)$, we say that it is \textbf{optimal}.
\end{theo}

Whatever the cardinality of $\F$, there always exists a trivial spectrum subspace of $\calA_s$ with dimension $n(n-1)$, and we can construct such a subspace as follows.
One takes a Lagrangian $\calL$ of $V$ (i.e., a totally $s$-singular subspace with dimension $n$), and
a complete flag $\calF=(W_0,\dots,W_n)$ of subspaces of $\calL$, and one considers the space $\calN_\calF$ of all endomorphisms
$u \in \calA_s$ that maps $W_i$ into $W_{i-1}$ for all $i \in \lcro 1,n\rcro$. One checks that every element in $\calN_\calF$ is nilpotent,
and that $\calN_\calF$ has dimension $n(n-1)$ (see \cite{dSPstructuredGerstenhaber1}).
To prove this, one can take a symplectic basis $(e_1,\dots,e_n,f_1,\dots,f_n)$ of $(V,s)$ such that $(e_1,\dots,e_i)$
spans $W_i$ for all $i \in \lcro 1,n\rcro$, and note that the matrices that represent the elements of $\calN_\calF$ in that basis
are exactly the matrices of the form
$$\begin{bmatrix}
A & B \\
0 & A^T
\end{bmatrix}$$
where $A \in \Mat_n(\F)$ is strictly upper-triangular and $B \in \Mata_n(\F)$.

\begin{lemma}[See lemma 3.6 in \cite{dSPlargeaffinealt}]\label{lemma:invariantsingular}
Let $(V,s)$ be a symplectic space with dimension $2n >0$, with $|\F| \geq 2n-1$.
An optimal trivial spectrum subspace of $\calA_s$ is irreducible if and only if it has no nontrivial
totally $s$-singular invariant subspace.
\end{lemma}

\begin{theo}[Theorem 1.14 from \cite{dSPlargeaffinealt}]\label{theo:trivialspectrumoptimal}
Let $(V,s)$ be a symplectic space with dimension $2n >2$, with $|\F| \geq 2n-1$,
and let $S$ be an irreducible optimal trivial spectrum subspace of $\calA_s$.
Then there is a quadratic extension $\mathbb{L} \subseteq \End(V)$
of $\F$ such that:
\begin{enumerate}[(i)]
\item The bilinear form $b_\lambda : (x,y) \mapsto s(x,\lambda y)$
is nonisotropic for all $\lambda \in \L \setminus \F \id_V$.
\item One has $S=\calA_s \cap \calA_{b_\lambda}$ whatever the choice of $\lambda \in \L \setminus \F \id_V$.
\end{enumerate}
The algebra $\L$ is then uniquely determined by $S$.
\end{theo}

The following converse statement also holds: assume that $2n \geq 4$, and let $\mathbb{L} \subseteq \End(V)$ be a quadratic extension of $\F$;
If the bilinear form $b_\lambda : (x,y) \mapsto s(x,\lambda y)$ is nonisotropic for some $\lambda \in \L \setminus \F \id_V$,
then it is nonisotropic for all $\lambda \in \L \setminus \F \id_V$,
and the space $\calA_s \cap \calA_{b_\lambda}$ is an irreducible optimal trivial spectrum subspace of $\calA_s$
(see proposition 1.13 in \cite{dSPlargeaffinealt}). However, we will not need this converse statement here.

\section{Proofs of the theorems}

\subsection{The upper bound on the dimension}\label{section:majodim}

Here we give a very short proof of Theorem \ref{theo:majodim}.
So, let $S$ be a subspace of diagonalisable elements in $\calA_s$, where $(V,s)$ is a symplectic space of dimension $2n \geq 2$.
By the remark that follows Theorem \ref{theo:trivialspectrummajo}, there exists a trivial spectrum subspace $T$ of $\calA_s$ with dimension $n(n-1)$.
Then $S \cap T=\{0\}$, and hence
$$\dim S \leq \dim \calA_s-\dim T=\frac{(2n)(2n-1)}{2}-n(n-1)=n^2.$$
Hence Theorem \ref{theo:majodim} is proved.

\subsection{Generalizing the examples}\label{section:examples}

Let us now generalize the example given in the introduction.
So, we let $(V,s)$ be a symplectic space of dimension $2n \geq 4$, we let
$\L$ be a quadratic field extension of $\F$ in $\End(V)$, and we assume that every $n$-by-$n$ symmetric matrix over $\F$
is diagonalisable.

As explained in the introduction, the latter assumption yields that $\F$ is formally real and Pythagorean, and in particular $\car(\F) \neq 2$.
Hence $\L$ is a separable extension of $\F$, and we can take the non-identity involution $\sigma : x \mapsto x^\star$ of it.
Now, we endow $V$ with its natural structure of $\L$-module, making it a vector space over $\L$,
and we will write $V^\L$ when we view $V$ with this structure of $\L$-vector space.
We can then consider Hermitian forms with respect to this structure for the involution $\sigma$.
To make things clearer, for us Hermitian forms are right-$\L$-linear and left-$\L$-semilinear, and their diagonal form $x \mapsto h(x,x)$
is valued in the Hermitian elements (i.e., the ones that are invariant under $\sigma$).
We call a \textbf{value} of $h$ any scalar of the form $h(x,x)$ for some $x \in V \setminus \{0\}$. Hence, values of $h$ are scalars in $\F$.

Let $h$ be a Hermitian form on $V^\L$. Let us fix $\kappa \in \L^\times$ such that $\kappa^\star=-\kappa$, so that
$\kappa^2 \in \F$.
For all $x,y$ in $V^\L$, we have a unique splitting $h(x,y)=b(x,y)\id_V+c(x,y)\kappa$ in which $b(x,y)$ and $c(x,y)$ belong to $\F$,
and since $h$ is Hermitian the form $c$ is alternating. Moreover, noting that
$\forall (x,y) \in V^2, \; b(x,y)=c(x,\kappa y)$, it is easily seen that $h$ is nondegenerate if and only if $c$ is nondegenerate.
When $h$ is a nondegenerate Hermitian form and $\lambda$ is an arbitrary element of $\F^\times$, we say that $\lambda c$ is a
\textbf{symplectic part} of $h$ (that we allow $\lambda$ to vary is naturally connected to the fact that $\kappa$ is not uniquely determined by $\L$).

Now, we assume that $-1$ is a square in $\L$. Then we can choose $\kappa$ such that $\kappa^2=-1$.
Indeed, $t^2+1$ is irreducible over $\F$ because $\F$ is formally real, and hence $\sigma$ must exchange the two roots of $t^2+1$.
Next, we assume that there exists a Hermitian form $h$ on $V^\L$ with symplectic part $s$ (with respect to $\kappa$)
and Gram matrix $I_n$ in some basis, and we assume that $-1$ is a square in $\L$.
As a consequence $N_{\L/\F}$ maps every element of $\L$ to the sum of two squares in $\F$. Because $\F$ is Pythagorean,
$N_{\L/\F}$ actually maps to squares in $\F$. It follows that the diagonal form $Q : x \in V \mapsto h(x,x)$
vanishes only at $0_V$ and all its values are squares in $\F$.

As a consequence, every linear subspace of $V^\L$ is regular with respect to $h$ (i.e., has trivial intersection with its $h$-orthogonal complement)
and has an orthonormal basis (i.e., a basis for which the Gram matrix of $h$ is an identity matrix).
Now, we consider the space $\calH_h$ of all $h$-selfadjoint endomorphisms of the space $V^\L$.
For every such endomorphism $u$, the form $(x,y) \mapsto h(x,u(y))$ is Hermitian, and hence $h(x,u(x)) \in \F$ for all $x \in V$,
which yields that $u$ is $s$-alternating. Besides $\calH_h$ is represented by the matrix space $\Math_n(\L)$ in any
$h$-orthonormal basis of $V^\L$, so $\dim_\F \calH_h=\dim_\F \Math_n(\L)=n^2$.

Next, we prove that every element of $\calH_h$ is diagonalisable as an endomorphism of the vector space $V^\L$, with eigenvalues in $\F$.
We can do this as follows: we let $u \in \calH_h$ and take a maximal decomposition
$V^\L=V_1 \overset{\bot_h}{\oplus} V_2  \overset{\bot_h}{\oplus} \cdots \overset{\bot_h}{\oplus} V_p$
into subspaces that are invariant under $u$ and pairwise $h$-orthogonal. Now, if some $V_i$ has a subspace $W$ that is invariant under $u$,
we use the fact that $u$ is $h$-Hermitian to find that $W^{\bot_h}$ is also invariant under $u$, and obtain a resplitting
$V_i=W \overset{\bot_h}{\oplus} (W^{\bot_h} \cap V_i)$, thanks to the fact that every linear subspace of $V^\L$ is $h$-regular.
Hence, for all $i \in \lcro 1,p\rcro$, the space $V_i$ is a minimal $u$-invariant subspaces, to the effect that the resulting
endomorphism $u_i$ is cyclic. To conclude, we will prove that for every $i \in \lcro 1,p\rcro$ there is a basis of $V_i$
in which the matrix of $u_i$ is symmetric with entries in $\F$ (not only in $\L$ !).
To see this, we consider the more general situation where we have a nonzero linear subspace $W$ of $V^\L$ that is invariant under $u$, and the
induced endomorphism $u_W$ is cyclic. Set $d:=\dim W$ and consider an associated cyclic vector $x$, and normalize it such that $Q(x)=1$, so that
$(u^k(x))_{0 \leq k <d}$ is a basis of $W$. Then, because of the properties of $Q : y \mapsto h(y,y)$,
we can apply the Gram-Schmidt orthonormalization process to this basis, recovering an orthonormal basis
$(e_1,\dots,e_d)$ of $W$ such that $u^k(x)\equiv \alpha_k e_{k+1}$ modulo $\Vect(e_1,\dots,e_{k})$ for all $k \in \lcro 0,d-1\rcro$,
where $\alpha_k \in \F^\times$. It easily follows that the matrix of $u_W$ in this new basis $(e_1,\dots,e_n)$ is of the form
$$S=\begin{bmatrix}
? & ? & \cdots & \cdots & ? \\
\beta_1 & ? & & \ddots & \vdots  \\
0 & \beta_2 & ? &  & \vdots \\
\vdots & & \ddots & ? & ? \\
0 & \cdots & 0 & \beta_{d-1} & ?
\end{bmatrix}$$
where $\beta_k:=\alpha_k/\alpha_{k-1}$ for all $k \in \lcro 1,d-1\rcro$, and in particular the $\beta_k$'s belong to $\F$.
Now, since $u$ is $h$-Hermitian and the basis under consideration is orthonormal with respect to $h$, 
the matrix $S$ must be Hermitian.
Hence, it can be rewritten
$$\begin{bmatrix}
? & \beta_1 & 0 & \cdots & 0 \\
\beta_1 & ? & & \ddots & \vdots \\
0 & \beta_2 & ? &  &  0 \\
\vdots & & \ddots & ? & \beta_{d-1} \\
0 & \cdots & 0 & \beta_{d-1} & ?
\end{bmatrix}$$
where all the diagonal entries belong to $\F$. Hence $S$ is symmetric with entries in $\F$.
As a consequence of our starting assumptions, $S$ is diagonalisable in $\Mat_n(\F)$, and in particular it has an eigenvalue in $\F$.

Now, let $i \in \lcro 1,p\rcro$. Applying the above to $W:=V_i$, we deduce that $V_i$ has a $1$-dimensional $u$-invariant subspace and the associated eigenvalue belongs to $\F$,
and because of the minimality of $V_i$ we conclude that $V_i$ is spanned by an eigenvector of $u$ with associated eigenvalue in $\F$.
This proves that $u$ is diagonalisable as an endomorphism of $V_\L$, with spectrum included in $\F$.
In particular, it is annihilated by a split polynomial with simple eigenvalues in $\F$,
which shows that it is also diagonalisable as an endomorphism of the $\F$-vector space $V$.

This completes the proof of the first statement of Theorem \ref{theo:main}.
The second part will be proved in the next sections, and before we do so
we also derive the implication (ii) $\Rightarrow$ (i) in Theorem \ref{theo:typefield}.
So, at this point we have proved that \emph{if} there exists a quadratic extension $\L \subseteq \End(V)$ of $\F$
and a Hermitian form on $V^\L$ with symplectic part $s$ and Gram matrix $I_n$ in some basis, and if
every matrix of $\Mats_n(\F)$ is diagonalisable (over $\F$) and $-1$ is a square in $\L$, then
there exists an $n^2$-dimensional linear subspace of $\calA_s$ that consists only of diagonalisable endomorphisms.

Now, we only assume that every matrix of $\Mats_n(\F)$ is diagonalisable over $\F$, and we prove the existence of the said extension $\L$
and of the said Hermitian form. To do this, we note that our assumptions yield that $\F$ is formally real.
Hence, the polynomial $t^2+1$ is irreducible over $\F$. We denote by $\mathbb{K}:=\F[t]/(t^2+1)$ the residue field,
consider the $\K$-vector space $E:=\K^n$, and the Hermitian form $h' : (X,Y) \mapsto X^\star Y$ on it, where $x \mapsto x^\star$
is the nonidentity automorphism of $\mathbb{K}$ over $\F$. Denoting by $s'$ a symplectic part of this form,
we note that $(E,s')$ and $(V,s)$ are symplectic spaces of dimension $2n$ over $\F$, and hence they are isometric.
We take a corresponding vector space isomorphism $\varphi : E \overset{\simeq}{\longrightarrow} V$, so that
$\forall (x,y) \in E^2, \; s(\varphi(x),\varphi(y))=s'(x,y)$.
Then, we consider the subalgebra
$$\L:=\{\varphi \circ (x \mapsto \lambda x) \circ \varphi^{-1} \mid \lambda \in \K\} \subseteq \End(V),$$
which is a quadratic extension of $\F \id_V$. Then it is easy to check that
$$h : (x,y) \mapsto h'(\varphi^{-1}(x),\varphi^{-1}(y))$$
is a Hermitian form on $V^\L$ and that $s$ is one of its symplectic parts (using the fact that $s'$ is a symplectic part of $h$).
The previous work yields that $\calH_h$ is a diagonalisable subspace of $\calA_s$ with dimension $n^2$. Hence we have proved that condition (i) in Theorem \ref{theo:typefield} holds.

\subsection{The case of $4$-dimensional symplectic spaces}\label{section:n=4}

Here, we quickly obtain limited yet crucial information on the case $n=2$. This information will help us avoid
finite fields (see also the appendix) and fields with characteristic $2$ in the proof of the second point of Theorem \ref{theo:main}.

\begin{lemma}\label{lemma:dim4}
Let $(V,s)$ be a $4$-dimensional symplectic space.
The space $\calA_s$ contains a $4$-dimensional linear subspace of diagonalisable endomorphisms only if $\F$ is formally real and Pythagorean.
\end{lemma}

For fields with characteristic other than $2$, the assumption can be weakened by requiring only the existence of a
$3$-dimensional linear subspace of diagonalisable $s$-alternating endomorphisms.

\begin{proof}
Assume that $\calA_s$ contains a $4$-dimensional linear subspace $S$ of diagonalisable endomorphisms.

We recall the notion of the pfaffian characteristic polynomial for an element of $\calA_s$
(see \cite{Involutions} pages 19-20).
For $u \in \calA_s$, the invariant factors $p_1(t),p_1(t),\dots,p_d(t),p_d(t)$ (in the Frobenius canonical form) come in pairs, and
the product $\pcp_u(t):=p_1(t) \cdots p_d(t)$ is the \textbf{pfaffian characteristic polynomial} of $u$.
It is an annihilating polynomial of $u$, and its square is the (traditional) characteristic polynomial of $u$. Here, because $n=4$
the reduced polynomial $\pcp_u(t)$ can be written $t^2-\trp(u)\, t+\nrp(u)$
where $\trp(u) \in \F$ and $\nrp(u) \in \F$ are, respectively, the \textbf{pfaffian trace} and the \textbf{pfaffian norm} of $u$
(to the effect that $\tr(u)=2\trp(u)$ and $\det(u)=\nrp(u)^2$).
Finally, it is known that the pfaffian trace is a linear form on $\calA_s$, and the pfaffian norm is a quadratic form on $\calA_s$.

Now, consider the linear subspace $S':=\{u \in S : \; \trp(u)=0\}$ of $S$. Since $\trp$ is a linear form on $\calA_s$, we
have $\dim S' \geq 3$. Let $u \in S'$. Then $u$ is diagonalisable, and in particular it is triangularizable,
to the effect that $\pcp_u(t)$ splits. As a consequence $\nrp(u)$ is a square in $\F$.
Moreover if $\nrp(u)=0$ then $u^2=0$, and hence $u=0$ because $u$ is diagonalisable.
It follows that the restriction of $\nrp$ to $S'$ is a nonisotropic quadratic form whose values are all squares.
Denote by $B$ its polar form, which might be degenerate if $\F$ has characteristic $2$.
Choose $x \in V \setminus \{0\}$, then note that $\{x\}^{\bot_B}$ has dimension at least $2$, so we can pick
$y \in \{x\}^{\bot_B} \setminus \F x$. Since $\nrp(x)$ and $\nrp(y)$ are nonzero squares,
by scaling we can assume that $\nrp(x)=\nrp(y)=1$. Because $B(x,y)=0$, we
deduce that $\nrp(\alpha x+\beta y)=\alpha^2+\beta^2$ is a nonzero square for all $(\alpha,\beta)\in \F^2 \setminus \{(0,0)\}$,
which proves that $\F$ is formally real and Pythagorean.
\end{proof}

\begin{Rem}
If $|\F|>2$ then the result can be derived from a general result on linear subspaces of quadratic elements in $\F$-algebras.
Indeed, it was proved in \cite{dSPdiagogeneral} (proposition ref there) that an $\F$-algebra contains a $3$-dimensional subspace of
diagonalisable quadratic elements (i.e., elements annihilated by a polynomial of degree $1$ or $2$ that splits with simple roots)
only if $\F$ is formally real and Pythagorean. This results applies here because it is known that the minimal polynomial of every element of 
$\calA_s$ has degree at most $n$. Alas, this result fails over $\F_2$, which justifies the independent proof we gave here.
\end{Rem}

\subsection{Basics on trace orthogonality}

We assume in this section that $\car(\F) \neq 2$.
It is then natural to consider the symmetric bilinear form
$$(u,v)\in \calA_s \mapsto \tr(uv) \in \F,$$
and we must immediately point out that it is non-degenerate.
We use a matrix viewpoint to see that this statement is equivalent to saying that, given $P \in \Mata_n(\F) \cap \GL_n(\F)$, the bilinear form
$$(A,B) \in \Mata_n(\F)^2 \mapsto \tr(P^{-1}AP^{-1} B)=\tr(AP^{-1}BP^{-1})$$
is non-degenerate. Yet here it is classical, because $\car(\F) \neq 2$, that the form
$(A,B) \in \Mata_n(\F)^2 \mapsto \tr(AB)$ is non-degenerate (indeed, the orthogonal complement of $\Mata_n(\F)$
for the extended nondegenerate symmetric bilinear form $(A,B) \in \Mat_n(\F)^2 \mapsto \tr(AB)$ is classically $\Mats_n(\F)$, and we have $\Mats_n(\F) \cap \Mata_n(\F)=\{0\}$
because $\car(\F) \neq 2$).

Noting that $B \mapsto P^{-1}BP^{-1}=-(P^{-1})^T B P^{-1}$ is an automorphism of the vector space $\Mata_n(\F)$, the conclusion follows.

Hence, for any linear subspace $S$ of $\calA_s$, we can consider (still assuming that $\car(\F) \neq 2$),
the trace-orthogonal complement
$$S^\bot:=\{v \in \calA_s : \; \forall u \in S, \; \tr(uv)=0\},$$
a linear subspace of $\calA_s$ which enjoys the properties that $\dim S^\bot=\dim \calA_s-\dim S$ and $S^{\bot\bot}=S$.

\subsection{The rank $2$ idempotent property}

\begin{Def}
A linear subspace $S$ of $\calA_s$ is said to have the \textbf{rank $2$ idempotent property} whenever,
for every $x \in V \setminus \{0\}$ there is a rank $2$ idempotent $\pi \in S$
such that $x \in \im \pi$.
\end{Def}

\begin{lemma}\label{lemma:trivialspectrum}
Assume that $\car(\F) \neq 2$, and let $S \subseteq \calA_s$ be a linear subspace with the rank $2$ idempotent property.
Then $S^\bot$ has trivial spectrum.
\end{lemma}

\begin{proof}
Let $x \in V \setminus \{0\}$ and $u \in S$ be such that $u(x)=\lambda x$ for some $\lambda \in \F$. We shall prove that $\lambda=0$.
The endomorphism $u$ is $s$-selfadjoint so it must leave $\{x\}^{\bot_s}$ invariant.
By the rank $2$ idempotent property, we find a rank $2$ idempotent $\pi \in S$
such that $x \in \im \pi$. Then $\im \pi$ is $s$-regular (indeed, $\pi$ is $s$-selfadjoint so $\Ker \pi=(\im \pi)^{\bot_s}$, and the result then
follows from the observation that $V=\im \pi \oplus \Ker \pi$). Hence we can extend $x$ into a symplectic basis $(x,y)$ of $\im \pi$.
Then we consider a symplectic basis $(e_1,\dots,e_{2n-2})$ of $(\im \pi)^{\bot_s}$, to the effect that
$(x,e_1,\dots,e_{2n-2})$ is a basis of $\{x\}^{\bot_s}$. The respective matrices of
$u$ and $\pi$ in the mixed basis $(x,e_1,\dots,e_{2n-2},y)$ are then
$$U=\begin{bmatrix}
\lambda & [?]_{1 \times (n-2)} & ? \\
[0]_{(n-2) \times 1} & [?]_{(n-2) \times (n-2)} & [?]_{(n-2) \times 1} \\
0 & [0]_{1 \times (n-2)} & \lambda
\end{bmatrix}$$
and
$$\Pi=\begin{bmatrix}
1 & [0]_{1 \times (n-2)} & 0 \\
[0]_{(n-2) \times 1} & [0]_{(n-2) \times (n-2)} & [0]_{(n-2) \times 1} \\
0 & [0]_{1 \times (n-2)} & 1
\end{bmatrix}.$$
Hence $\tr(U\Pi)=2\lambda$. Yet we must have $\tr(U\Pi)=\tr(u\pi)=0$ since $\pi \in S$ and $u \in S^\bot$.
Hence $\lambda=0$, which is the claimed result.
\end{proof}

\subsection{The key inductive step}

\begin{lemma}\label{lemma:inductionlemma}
Let $(V,s)$ be a symplectic space with dimension $2n \geq 4$.
Let $S$ be a diagonalisable linear subspace of $\calA_s$ with dimension $n^2$.
Then:
\begin{enumerate}[(i)]
\item $S$ has the rank $2$ idempotent property;
\item There exists a symplectic space $(V',s')$ (over $\F$) with dimension $2(n-1)$, together with a
diagonalisable linear subspace $S'$ of $\calA_{s'}$ with dimension $(n-1)^2$.
\end{enumerate}
\end{lemma}

\begin{proof}
Let us take an arbitrary vector $x \in V \setminus \{0\}$.
Every $u \in S$ maps $x$ into $\{x\}^{\bot_s}$.
We consider the linear subspace
$$T:=\{u \in S : u(x) \in \F x\},$$
which is the kernel of the linear mapping $u \in S \mapsto [u(x)] \in \{x\}^{\bot_s}/\F x$.
By the rank theorem, we have
$$\dim T \geq n^2-(2n-2)=(n-1)^2+1.$$
Every element $u$ of $T$ leaves $\F x$ and $\{x\}^{\bot_s}$ invariant, and hence induces an endomorphism
$\overline{u}$ of the quotient vector space $V':=\{x\}^{\bot_s}/\F x$, which we equip with the symplectic form $s'$ induced by $s$;
then $\overline{u}$ is diagonalisable and $s'$-alternating.
We consider the projection
$$\Phi : u \in T \mapsto \overline{u} \in \calA_{s'},$$
whose range $\Phi(T)$ is then a diagonalisable linear subspace of $\calA_{s'}$.
By Theorem \ref{theo:majodim} we have $\dim \Phi(T) \leq (n-1)^2$, and hence by the rank theorem
$\dim \Ker \Phi \geq 1$.

Now, we prove that $\dim \Ker \Phi=1$.
To see this, we consider the mapping
$$\Theta : u \in \Ker \Phi \mapsto u(x) \in \F x,$$
which has rank at most $1$. Its kernel is the set of all $u \in S$ such that $u(x)=0$, $u$ maps $\{x\}^{\bot_s}$ into $\F x$ and $V$ into $\{x\}^{\bot_s}$.
All such maps $u$ satisfy $u^3=0$, yet they should be diagonalisable, and hence $\Ker \Theta=\{0\}$.
This yields $\dim \Ker \Phi \leq 1$, and as a consequence we obtain that $\Theta$ is an isomorphism and that $\dim \Phi(T)=(n-1)^2$.
Thanks to the latter, point (ii) is now proved.

To conclude, we pick $\pi \in \Ker \Phi$ such that $\pi(x)=x$, thanks to the fact that $\Theta$ is bijective.
As in the proof of Lemma \ref{lemma:trivialspectrum}, it is then seen that in some basis of $V$ the matrix of $\pi$ can be written
$$\begin{bmatrix}
1 & [?]_{1 \times (n-2)} & ? \\
[0]_{(n-2) \times 1} & [0]_{(n-2) \times (n-2)} & [?]_{(n-2) \times 1} \\
0 & [0]_{1 \times (n-2)} & 1
\end{bmatrix}.$$
Hence the characteristic polynomial of $\pi$ is $(t-1)^2 t^{2n-2}$. Since $\pi$ is diagonalisable, we deduce
that its minimal polynomial divides $(t-1)t$, i.e., $\pi$ is idempotent. Finally $x \in \im \pi$. Varying $x$ yields point (i).
\end{proof}

Proceeding by induction on $n$, which is initialized thanks to Lemma \ref{lemma:dim4}, with the inductive
step climbed thanks to point (ii) of the previous lemma, we deduce:

\begin{cor}\label{cor:FRP}
Let $(V,s)$ be a symplectic space with dimension $2n \geq 4$.
Assume that $\calA_s$ has a diagonalisable linear subspace with dimension $n^2$.
Then $\F$ is formally real and Pythagorean.
\end{cor}

\subsection{Final analysis of the solutions}\label{section:finishproof}

Now, we are ready to complete the proof of the second part of Theorem \ref{theo:main}.
The induction has been performed earlier to obtain Corollary \ref{cor:FRP}, and now we will
use a direct proof.
So, let $(V,s)$ be a symplectic space over $\F$ with dimension $2n \geq 4$, and let
$S$ be a diagonalisable linear subspace of $\calA_s$ with dimension $n^2$.

By Corollary \ref{cor:FRP}, the field $\F$ is formally real and Pythagorean, and in particular it is infinite, with characteristic different from $2$.
This clears the way, as in Theorem \ref{theo:trivialspectrumoptimal} the assumption on the cardinality of $\F$ is automatically satisfied, and
trace orthogonality can be used in $\calA_s$.

So, we naturally consider the trace-orthogonal subspace $S^\bot$ in $\calA_s$.
By Lemma \ref{lemma:inductionlemma}, $S$ has the rank $2$ idempotent property, and then
thanks to the condition $\car(\F) \neq 2$ we can use Lemma \ref{lemma:trivialspectrum}
to recover that $S^\bot$ has trivial spectrum. Then, we note that
$$\dim S^{\bot}=\dim \calA_s-\dim S=n(2n-1)-n^2=n(n-1),$$
which is the maximal possible dimension for a trivial spectrum subspace of $\calA_s$.
Hence the classification of the optimal trivial spectrum subspaces can be used,
but it is a good idea to notice first that $S^\bot$ is irreducible:

\begin{claim}
The space $S^\bot$ is irreducible.
\end{claim}

\begin{proof}
Assume on the contrary that $S^\bot$ is not irreducible. Then, by Lemma
\ref{lemma:invariantsingular} there is a \emph{totally $s$-singular} subspace $W$ of $V$ that is invariant under all the elements of $S^\bot$.

From there, we will create a nonzero nilpotent element in $S$, contradicting the starting assumptions.
To do so, we pick $x_0 \in W \setminus \{0\}$ and $y_0 \in W^{\bot_s} \setminus \F x_0$ (which is possible because $2n \geq 4$).
Let us consider the \emph{$s$-alternating $2$-tensor}
$$u : z \in V \mapsto s(z,x_0)\,y_0-s(z,y_0)\,x_0 \in V.$$
Note that for all $z \in V$,
$$s(z,u(z))=s(z,x_0)\,s(z,y_0)-s(z,y_0)\,s(z,x_0)=0,$$
to the effect that $u$ is $s$-alternating. Next, since $x_0$ and $y_0$ are linearly independent,
the linear forms $s(x_0,-)$ and $s(y_0,-)$ are also linearly independent, and from there it is classical from tensor algebra
that $u$ has rank $2$, with range $\Vect(x_0,y_0)$ and kernel $\{x_0,y_0\}^{\bot_s}$.
Yet $u(x_0)=0$ and $u(y_0)=0$, whence $u^2=0$. Therefore $u$ is not diagonalisable.

To finish the proof, let $v \in S^{\bot}$. We note that
$$\tr(vu)=s(v(y_0),x_0)-s(v(x_0),y_0)=2 s(y_0,v(x_0)),$$
where the second identity comes from having $v$ in $\calA_s$. Yet since
$x_0 \in W$ we have $v(x_0) \in W$, and hence $y_0$ is $s$-orthogonal to $v(x_0)$.
We conclude that $\tr(vu)=0$ for all $v \in S^{\bot}$ and hence $u \in S^{\bot\bot}=S$.
This contradiction completes the proof.
\end{proof}

Now, we can use Theorem \ref{theo:trivialspectrumoptimal} to understand the structure of $S^\bot$.
We obtain a quadratic extension $\L$ of $\F \id_V$ inside $\End(V)$
such that, whatever the choice of $\lambda \in \L \setminus \F \id_V$, the form
$b_\lambda : (x,y) \mapsto s(x,\lambda y)$ is nonisotropic, and $S^\bot=\calA_s \cap \calA_{b_\lambda}$.
Moreover, $\L$ is uniquely determined by $S^\bot$, so it is uniquely determined by $S$ itself.

Now, we must further analyze things.

\begin{claim}\label{claim:id}
One has $\id_V \in S$.
\end{claim}

\begin{proof}
Note that $\id_V \in \calA_s$. Now, if $\id_V \not\in S$ then $\F \id_V \oplus S$ is a linear subspace of $\calA_s$
in which every element is diagonalisable, and this space has dimension $n^2+1$, in contradiction with Theorem \ref{theo:majodim}.
\end{proof}

Now, we take advantage of the fact that $\car(\F) \neq 2$ to simplify the picture. We choose $a \in \L \setminus \F$
such that $a^2 \in \F$ (i.e., $a$ is a Hermitian element with respect to the non-identity involution of $\L$ over $\F$).

In the next step, we retrieve the structure of $S$ as a function of $s$ and $a$.
To do so, we recall the adjunction involution $u \in \End(V) \mapsto u^\star \in \End(V)$ with respect to $s$.

\begin{claim}\label{claim:skewhook}
The space $S$ is the set of all endomorphisms of type
$a^\star u-u a$ with $u \in \End(V)$ such that $u^\star=-u$.
\end{claim}

\begin{proof}
We note that the trace form on $\calA_s$ is simply a restriction of the global trace bilinear form on
$\End(V)^2$, and for a linear subspace $T$ of $\End(V)$ we denote by $T^o$ its orthogonal complement for the latter.
Hence, given a linear subspace $T$ of $\calA_s$, we have
$$T^\bot=\calA_s \cap T^o.$$

Next, let $b : (x,y) \mapsto b(x,y)$ be an arbitrary nondegenerate bilinear form on $S$, and denote by
$b^t : (x,y) \mapsto b(y,x)$ the transposed form.
We denote by $\calS_b$ the space of all $u \in \End(V)$ such that $(x,y) \mapsto b(x,u(y))$ is \emph{symmetric},
and likewise for $\calS_s$. Note that an endomorphism $u$ of $V$ belongs to $\calS_s$ if and only if $u^\star=-u$.

Just like for alternating endomorphisms, one sees that $\calS_b$ is isomorphic to the space of all symmetric bilinear forms on $V$,
and hence its dimension is $\dbinom{2n+1}{2}$.
Now, let $u \in \calS_{b^t}$ and $v \in \calA_b$.
Taking the Gram matrix $P$ of $b$ in some basis, the respective matrices of $u$ and $v$ in that basis can then be written as $(P^T)^{-1} S$ and $P^{-1} A$,
where $S \in \Mats_{2n}(\F)$ and $A \in \Mata_{2n}(\F)$. Hence $\tr(uv)=\tr((P^T)^{-1} S P^{-1} A)=0$ because
$(P^T)^{-1} S P^{-1}$ is symmetric and $A$ is alternating.
Hence $\calS_{b^t} \subseteq (\calA_b)^\circ$, and because the dimensions are equal we conclude that $\calS_{b^t}=(\calA_b)^\circ$.

Now, we apply this to $b: (x,y) \mapsto s(x,a(y))$ to recover that
$$(S^\bot)^\circ=(\calA_b \cap \calA_s)^\circ=(\calA_b)^\circ + (\calA_s)^\circ=\calS_{b^t} + \calS_{s^t}=\calS_{b^t} + \calS_{s}.$$
Hence
$$S=\calA_s \cap (S^\bot)^\circ=\calA_s \cap (\calS_{b^t} + \calS_{s}).$$
Yet, every $u \in \End(V)$ has a unique splitting $u=u_a+u_s$ with $u_a \in \calA_s$ and $u_s \in \calS_s$,
and more clearly $u_a=\frac{1}{2}\,(u+u^\star)$ and $u_s=\frac{1}{2}\,(u-u^\star)$, with the first part called the selfadjoint part of $u$ (with respect to $s$).
Then one deduces from the equality $S=\calA_s \cap (\calS_{b^t} + \calS_{s})$ that $S$ consists of the selfadjoint parts of the elements of
$\calS_{b^t}$. Indeed, if we let $u \in S$, then $u$ is selfadjoint and $u=v+w$ for some $v \in \calS_{b^t}$ and some $w \in \calS_s$,
so $v=u-w$ and $u$ is the selfadjoint part of $v$. Conversely, given $v \in \calS_{b^t}$, we split $v=u+w$ for some $u \in \calA_s$ and some $w \in \calS_s$,
and deduce that $u=v-w \in \calA_s \cap (\calS_{b^t} + \calS_{s})=S$.

Now, $b^t : (x,y) \mapsto s(y,a(x))=-s(a(x),y)=-s(x,a^\star(y))$.
Let $u \in \End(V)$. Then $u$ is $b^t$-symmetric if and only if $a^\star u$ is $s$-symmetric, and because $a^2 \in \F^\times \id_V$,
this amounts to having $u=a^\star v$ for some $v \in \calS_s$.
For each such $u$, the $s$-selfadjoint part of $u$ is $\frac{1}{2}\,(a^\star v+v^\star a)=\frac{1}{2}\,(a^\star v-v a)$. This yields
the claimed result because $\calS_s$ is a linear subspace of $\End(V)$.
\end{proof}

From there, we can quickly move to the conclusion.

\begin{claim}\label{claim:asymmetric}
The map $a$ is $s$-symmetric.
\end{claim}

\begin{proof}
By combining Claims \ref{claim:id} and \ref{claim:skewhook}, we find that $\id_V=a^\star u-u a$ for some $u \in \calS_s$.
Now, remember that $a^2=\lambda\id_V$ for some $\lambda \in \F^\times$.
Left-multiplying with $a^\star$ and right-multiplying with $a$, we find $a^\star a=\lambda ua-\lambda a^\star u=-\lambda \id_V$.
Hence $a^\star=-\lambda a^{-1}=-a$.
\end{proof}

In other words, the form $b : (x,y) \mapsto s(x,a(y))$ is symmetric.

\begin{claim}\label{claim:commutation}
Every element of $S$ commutes with $a$.
\end{claim}

\begin{proof}
Let $u \in S$. Then $u=a^\star v-va=-(av+va)$ for some $v \in \End(V)$, and we deduce that
$au=-\lambda v-ava$ and $ua=-ava-\lambda v$.
\end{proof}

Finally, we consider the mapping
$$h : (x,y) \in V^2 \mapsto b(x,y)\id_V+s(x,y)\,a \in \L.$$
We claim that it is a nondegenerate Hermitian form on the $\L$-vector space $V^\L$.
Denote by $\sigma$ the non-identity involution of $\L$ over $\F$.
To start with, $h$ is clearly $\F$-bilinear. Next, $h(x,x)=b(x,x)\,\id_V \in \F^\times \id_V$ for all $x \in V \setminus \{0\}$,
and hence $h$ is nonisotropic. Moreover $h(y,x)= b(x,y)\,\id_V-s(x,y)\,a=\sigma(h(x,y))$ for all $(x,y)\in V^2$.
It remains to check that $h$ is right-$\L$-linear, and for this it suffices to note that, for all $x,y$ in $V$,
\begin{multline*}
h(x,a y)= b(x,a y)\id_V+s(x,ay)\,a=\lambda s(x,y)\id_V+ b(x, y) a \\
=a(b(x,y)\id_V+s(x,y) a)=a h(x,y).
\end{multline*}
The nondegeneracy of $h$ is then immediately obtained by noting that it is nonisotropic.

\begin{claim}
One has $S=\calH_h$.
\end{claim}

\begin{proof}
Claim \ref{claim:commutation} yields $S \subseteq \End(V^\L)$.
Letting $u \in S$, we wish to prove that $u$ is $h$-Hermitian.
Yet this amounts to proving that $b(x,u(y))=b(y,u(x))$ and $s(x,u(y))=-s(y,u(x))$ for all $(x,y)\in V^2$.
The second identity comes from the fact that $u$ is $s$-alternating.
The first one can be rewritten $\forall (x,y)\in V^2, \; s(x,au(y))=s(y,au(x))$, and it comes from the observation that $(au)^\star=u^\star a^\star=-ua=-au$,
thanks to Claims \ref{claim:asymmetric} and \ref{claim:commutation}.

Therefore $S \subseteq \calH_h$, and we combine this with the observation that $\dim_\F S=n^2=\dim_\F \calH_h$ to conclude.
\end{proof}

The conclusion is very close now. We can take an orthogonal basis of $h$, so that the Gram matrix of $h$ in that basis
is a diagonal matrix $D=\Diag(d_1,\dots,d_n)$ whose diagonal entries $d_1,\dots,d_n$ all belong to $\F^\times$.
Of course, here for a matrix $M=(m_{i,j})_{1 \leq i,j \leq n} \in \Mat_n(\mathbb{L})$ we write $M^\star:=(\sigma(m_{j,i}))_{1 \leq i,j \leq n}$ its transconjugate with respect to $\sigma$.
Since every element of $\calH_h$ is diagonalisable as an endomorphism of $V$, and hence also as an endomorphism of the $\L$-vector space $V^\L$
with eigenvalues in $\F$, we learn that $D^{-1} H$ is diagonalisable in $\Mat_n(\L)$ and with eigenvalues in $\F$ for every
$H \in \Math_n(\mathbb{L})$.
To conclude, we take $i \in \lcro 2,n\rcro$ and consider the special case $H=E_{1,i}+E_{i,1}$:
the characteristic polynomial of the product $D^{-1} H$ is then a multiple of $t^2-(d_1 d_i)^{-1}$, and we deduce that
$d_1 d_i$ is a square in $\F$. Hence $d_i=d_1^{-1} (\lambda_i)^2=d_1 (d_1^{-1} \lambda_i)^2$ for some $\lambda_i \in \F^\times$.
Hence, by scaling the basis we can assume that $D=d_1 I_n$.
Then we replace $h$ with $d_1^{-1} h$, which has the same Hermitian endomorphisms, but now $d_1^{-1} h$ has Gram matrix $I_n$ in some basis,
and $s$ as one of its symplectic parts.

Now, every matrix in $\Math_n(\L)$ is diagonalisable with all its eigenvalues in $\F$, and in particular every matrix of $\Mats_n(\F)$ is diagonalisable
in $\Mat_n(\L)$ with all its eigenvalues in $\F$. Just like in Section \ref{section:examples}, we can use the annihilating polynomials to deduce that
every element of $\Mats_n(\F)$ is diagonalisable over $\F$ (i.e., conjugated to a diagonal matrix through a matrix of $\GL_n(\F)$). This completes in particular
the proof of implication (i) $\Rightarrow$ (ii) in Theorem \ref{theo:typefield}.

Let us finish. For all $\lambda \in \L$ we now have that $\lambda E_{1,2}+\sigma(\lambda) E_{2,1}$
is diagonalisable with eigenvalues in $\F$, and in particular its characteristic polynomial $t^{n-2}(t^2-\lambda\sigma(\lambda))$ splits over $\F$.
Hence $\lambda \sigma(\lambda)$ is a square in $\F$ for all $\lambda \in \L$, and by taking in particular a nonzero element $\lambda$ such that $\sigma(\lambda)=-\lambda$
we deduce that $-1$ is a square in $\L$.

This singlehandedly completes the proof of Theorem \ref{theo:main} (excluding the uniqueness statement regarding $\L$ and $h$) and
of the implication (i) $\Rightarrow$ (ii) in Theorem~\ref{theo:typefield}.

\subsection{Uniqueness of the pair $(\L,h)$}\label{section:uniquenessL}

Now we turn to uniqueness statements. Recall that $\F$ is formally real and Pythagorean. Let $\L$ be a quadratic extension of $\F$ inside $\End(V)$, and
$h$ be a Hermitian form on $V^\L$ that has a Gram matrix of the form $I_n$ and for which $s$ is a symplectic part.
In particular, $h$ is nonisotropic.
We set $S:=\calH_h$. That $\L$ is uniquely determined by $S$ as a linear subspace of $\End(V)$ comes from the following observation:

\begin{lemma}\label{lemma:centralizer}
The algebra $\L$ is the centralizer of $\calH_h$ in $\End(V)$.
\end{lemma}

\begin{proof}
Obviously $\L$ is included in the centralizer of $\calH_h$ in $\End(V)$, and we need to prove the converse inclusion.
So, let $u \in \End(V)$ commute with every $h$-Hermitian endomorphism of $V^\L$.
Let $x \in V \setminus \{0\}$. Then $u$ commutes with the $h$-orthogonal projection on $\L x$, and hence $u$ leaves $\L x$ invariant.

Now, let us choose an $h$-orthonormal basis $(e_1,\dots,e_n)$ of $V$.
For all $i \in \lcro 1,n\rcro$, we find an endomorphism $u_i$ of the $\F$-vector space $\L$ such that
$\forall \lambda \in \L, \; u(\lambda e_i)=u_i(\lambda) e_i$.
Let $i \in \lcro 2,n\rcro$.
Let $\lambda \in \L$, and take the $h$-Hermitian endomorphism $v$ of $V^\L$ with matrix $\sigma(\lambda) E_{1,i}+\lambda E_{i,1}$ in that basis.
Watching the commutation of $u$ and $v$ on the subspace $\L e_1$, we find that $u_i(\lambda \mu)=\lambda u_1(\mu)$ for all $\mu \in \L$.
The special case $\lambda=1$ yields $u_1=u_i$, and then the general case yields $u_1 : x \mapsto \alpha x$ for some $\alpha \in \L$
(note how this uses $n \geq 2$). Hence $u=\alpha \in \L$.
\end{proof}

Moreover, obviously $\calH_{\alpha h}=\calH_h$ for all $\alpha \in \F^\times$.
Now, take another pair $(\mathbb{L}',h')$, with the same assumptions, such that $S=\calH_{h'}$.
By Lemma \ref{lemma:centralizer}, we obtain $\mathbb{L}=\mathbb{L'}$. Then it is classical that $\calH_h=\calH_{h'}$ ensures that $h'=\alpha h$ for some $\alpha \in \F^\times$.
For instance, one can prove this as follows:
\begin{itemize}
\item For every $x \in V \setminus \{0\}$, the orthogonal projection $\pi$ on $\L x$ with respect to $h$ belongs to $\calH_h$, and hence to $\calH_{h'}$,
to the effect that $x$ has the same orthogonal complement with respect to $h$ and $h'$.
\item There is a unique $u \in \End_\L(V)$ such that $\forall (x,y)\in V^2, \; h'(x,y)=h(x,u(y))$.
Let $y \in V$. Then for every $x \in V$ we have $h(x,y)=0 \Leftrightarrow h'(x,y)=0 \Leftrightarrow h(x,u(y))=0$.
Hence by taking the double orthogonal complement we deduce that $u(y) \in \L y$.
\item Classically, the second point shows that $u=\alpha \id_V$ for some $\alpha \in \L$, because $u$ is $\L$-linear.
Hence $h'=\alpha h$. And finally $\alpha \in \F^\times$ since $h'$ is a nondegenerate Hermitian form.
\end{itemize}

Hence the uniqueness statement in Theorem \ref{theo:main} is proved.

\subsection{Orbits of solutions}\label{section:groupaction}

We close the study by proving Theorem \ref{theo:groupaction}, which will use some elements of the previous proof.

Let $S \subseteq \calA_s$ be a diagonalisable linear subspace with dimension $n^2$.
Then $\F$ is formally real and Pythagorean, the
centralizer $\L$ of $S$ in $\End(V)$ is an extension of degree $2$ of $\F$ in which $-1$ is a square,
and we can choose $\kappa \in \L$ such that $\kappa^2=-\id_V$.
We know from the study in Section \ref{section:finishproof} that $h : (x,y) \mapsto s(x,\kappa y)\id_V+s(x,y)\kappa$ is a Hermitian form on the $\mathbb{L}$-vector space $V^\L$,
that $S=\calH_h$, and that $h$ has Gram matrix $\lambda I_n$ in some basis, for some $\lambda \in \F^\times$.

The values of $h$ are the multiples of $\lambda$ with the squares in $\F^\times$, and one might be tempted to attach to $S$
the coset of $\lambda$ in $\F^\times/(\F^\times)^2$, but this coset does not solely depend on $S$: it also depends on the specific choice of $\kappa$.
The only alternative choice is to take $-\kappa$, for which the corresponding Hermitian form is $-h$.
Hence, a relevant invariant is the coset
$$\delta(S):=[\lambda] \in \F^\times/ \{\pm \alpha^2 \mid \alpha \in \F^\times\}.$$
Now, take $\varphi \in \Sp(s)$ and set $S':=\varphi S \varphi^{-1}$ and $\mathbb{L}':=\varphi \mathbb{L} \varphi^{-1}=\Vect(\id_V,\kappa')$
for $\kappa':=\varphi \kappa \varphi^{-1}$. Then one sees that
$h' : (x,y) \mapsto s(x,\kappa' y)\id_V+s(x,y) \kappa'$ is a Hermitian form on $V^{\L'}$, that
$S'=\calH_{h'}$ and that $h'$ has Gram matrix $\lambda I_n$ in some basis.
Therefore $\delta(S)=\delta(S')$.

Next, we take two diagonalisable linear subspaces $S$ and $S'$ of $\calA_s$, both with dimension $n^2$.
Two points remain to be proved:
\begin{enumerate}[(a)]
\item That $S$ and $S'$ are conjugated under the action of $\GSp(s)$.
\item That if $\delta(S)=\delta(S')$ then $S$ and $S'$ are conjugated under the action of $\Sp(s)$.
\end{enumerate}
We denote by $\mathbb{L}$ and $\mathbb{L}'$ the respective centralizers of $S$ and $S'$ in $\End(V)$,
and we pick elements $\kappa \in \mathbb{L}$ and $\kappa' \in \mathbb{L}'$ such that
$\kappa^2=-\id_V=(\kappa')^2$.
This yields an isomorphism $\theta : \L \overset{\simeq}{\longrightarrow} \L'$ of $\F$-algebras such that $\theta(\kappa)=\kappa'$.
For the Hermitian forms
$$h : (x,y) \in V^2 \mapsto s(x,\kappa y)\id_V+ s(x,y)\kappa$$
and
$$h' : (x,y) \in V^2 \mapsto s(x,\kappa' y)\id_V+ s(x,y) \kappa',$$
respectively on the $\L$-vector space $V^\L$ and the $\L'$-vector space $V^{\L'}$,
we have Gram matrices $\lambda I_n$ and $\lambda' I_n$ in some bases, with $\lambda$ and $\lambda'$ in $\F^\times$.
Let us endow $V$ with the twisted structure of $\L$-vector space where we define the scalar multiplication by
$$\alpha.x:=\theta(\alpha)[x],$$
and denote the resulting $\L$-vector space by $V^{\L,\theta}$.
We find that  $h'' : (x,y) \mapsto \theta^{-1}(\lambda (\lambda')^{-1} h'(x,y))$ is a Hermitian form on $V^{\L,\theta}$
with Gram matrix $\lambda I_n$ in some basis. It follows that $h$ is equivalent to $h''$, which yields an isomorphism
$\varphi : V^\L \overset{\simeq}{\longrightarrow} V^{\L,\theta}$ of $\L$-vector spaces
such that
\begin{equation}\label{eq:transformhermitian}
\forall (x,y)\in V^2, \; \theta^{-1}\bigl(\lambda (\lambda')^{-1} h'(\varphi(x),\varphi(y))\bigr)=h(x,y).
\end{equation}
Now, let $u \in \End(V)$. Then
\begin{align*}
u \in \calH_{h'} & \Leftrightarrow \forall (x,y)\in V^2, \; h'(x,u(y))=h'(u(x),y) \\
& \Leftrightarrow \forall (x,y)\in V^2, \; h'(\varphi(x),u(\varphi(y)))=h'(u(\varphi(x)),\varphi(y)) \\
& \Leftrightarrow \forall (x,y)\in V^2, \; h'(\varphi(x),\varphi(\varphi^{-1}u(\varphi(y))))=h'(\varphi(\varphi^{-1}u(\varphi(x)))),\varphi(y)) \\
& \Leftrightarrow \forall (x,y)\in V^2, \; h(x,(\varphi^{-1}u\varphi)(y))=h((\varphi^{-1}u\varphi)(x),y),
\end{align*}
which shows that $S'=\calH_{h'}=\varphi \calH_h \varphi^{-1}=\varphi S \varphi^{-1}$.
Next, for all $(x,y)\in V^2$ we rewrite \eqref{eq:transformhermitian} as
$$\lambda (\lambda')^{-1} s(\varphi(x),\kappa'(\varphi(y)))\id_V+\lambda (\lambda')^{-1} s(\varphi(x),\varphi(y)) \kappa=
s(x,\kappa(y))\id_V+s(x,y)\kappa$$
and by extracting the coefficient on $\kappa$ we deduce that $\lambda (\lambda')^{-1} s(\varphi(x),\varphi(y))=s(x,y)$.
It ensues that $\varphi \in \GSp(s)$. Hence $S'$ and $S$ are conjugated under the action of $\GSp(s)$.

Assume now that $\delta(S)=\delta(S')$, to the effect that $\lambda=\pm \alpha^2 \lambda'$ for some $\alpha \in \F^\times$.
\begin{itemize}
\item Assume first that $\lambda=\alpha^2 \lambda'$. Then $h$ and $h''$ are equivalent as Hermitian forms on the
$\L$-vector spaces $V^\L$ and $V^{\L,\theta}$, and by following the previous proof we directly find that $\alpha \varphi \in \Sp(s)$.
As $S'=\varphi S \varphi^{-1}=(\alpha \varphi) S (\alpha \varphi)^{-1}$, we conclude that $S$ are $S'$ are conjugated under the action of $\Sp(s)$.

\item Assume finally that $\lambda=-\alpha^2 \lambda'$. Then we change the choice of $\kappa'$ and replace it with $-\kappa'$: this
has the effect of replacing $h'$ with $-h'$, which takes the value $-\lambda'$. Then we are reduced to the previous case,
and again we conclude that $S$ are $S'$ are conjugated under the action of $\Sp(s)$.
\end{itemize}
This completes the proof of Theorem \ref{theo:groupaction}.

\appendix

\section{Appendix. The case of fields with the Motzkin-Taussky property}

In this appendix, we consider the situation which is essentially the polar opposite of the one considered in this article.
We consider fields over which every linear subspace of diagonalisable endomorphisms is simultaneously diagonalisable.
For lack of a better terminology, we call them Motzkin-Taussky fields.

\begin{Def}
Let $\F$ be a field. We say that $\F$ is a \textbf{Motzkin-Taussky field} when one of the following equivalent conditions holds:
\begin{enumerate}[(i)]
\item For any $n \geq 1$ and any pair $(A,B) \in \Mat_n(\F)^2$, if every linear combination of $A$ and $B$ is diagonalisable then $AB=BA$.
\item For any finite-dimensional vector space $V$ over $\F$ and any diagonalisable linear subspace $S$ of $\End(V)$,
there is a basis of $V$ made of common eigenvectors for all the elements of $S$.
\end{enumerate}
\end{Def}

The equivalence between these conditions is an obvious consequence of the classical simultaneous diagonalisation theorem:
a subset of endomorphisms has a basis of common eigenvectors if and only if all the endomorphisms in the subset are diagonalisable and
they commute.

The celebrated theorem of Motzkin and Taussky \cite{MoTau2} states that any algebraically closed field with characteristic $0$ is \ldots\ a Motzkin-Taussky field.
Besides, every finite field is a Motzkin-Taussky field, and so is every Hilbertian field of characteristic zero, and in particular every number field
(see section 2 in \cite{dSPdiagogeneral}).
For a Motzkin-Taussky field $\F$ and an $n$-dimensional vector space $V$ over $\F$, it is clear that all the maximal diagonalisable subspaces
of $\End(V)$ have dimension $n$ and form a single orbit under the action of $\GL(V)$ by conjugation:
one simply takes a fixed basis $(e_1,\dots,e_n)$ and considers the space of all endomorphisms that are represented by a diagonal matrix in this basis.
All the maximal diagonalisable subspaces are of this kind.

In this short appendix, we simply wish to adapt the previous results to the situation of alternating endomorphisms.
So, let $(V,s)$ be a symplectic space with dimension $2n>0$, let
$\calL$ and $\calL'$ be transverse Lagrangians of it, and $\bfB=(e_1,\dots,e_n)$ be an arbitrary basis of $\calL$.
Denote by $\calD_{\calL,\calL',\mathbf{B}}$ the linear subspace consisting of all the elements of $\calA_s$ that leave $\calL$ and $\calL'$ invariant and
for which $e_1,\dots,e_n$ are eigenvectors. Because $\calL$ and $\calL'$ are transverse Lagrangians
it is known that there is a (unique) basis $(f_1,\dots,f_n)$ of $\calL$ such that
$s(e_i,f_j)=\delta_{i,j}$ for all $(i,j)\in \lcro 1,n\rcro^2$, to the effect that $(e_1,\dots,e_n,f_1,\dots,f_n)$ is a symplectic basis of
$(V,s)$.
Hence the elements of $\calD_{\calL,\calL',\mathbf{B}}$ are the endomorphisms of $V$ with matrix in the basis $(e_1,\dots,e_n,f_1,\dots,f_n)$ of the form
$\begin{bmatrix}
D & [0]_{n \times n} \\
[0]_{n \times n} & D
\end{bmatrix}$
where $D$ is a diagonal matrix of $\Mat_n(\F)$. Obviously, all of them are diagonalisable,
and $\dim(\calD_{\calL,\calL',\mathbf{B}})=n$.

Next, we also note that any two spaces of the above form are conjugated under the action of the symplectic group of $(V,s)$.
To see this, let $(\calL_1,\calL'_1,\mathbf{B}_1)$ and $(\calL_2,\calL'_2,\mathbf{B}_2)$ be triples of the previous kind.
For each $i \in \{1,2\}$, write $\mathbf{B}_i=(e_1^{(i)},\dots,e_n^{(i)})$ and extend it into a symplectic basis $(e_1^{(i)},\dots,e_n^{(i)},f_1^{(i)},\dots,f_n^{(i)})$
in which the last $n$ vectors span $\calL'_i$. Then there is a (unique) $\varphi \in \Sp(s)$ that maps
$(e_1^{(1)},\dots,e_n^{(1)},f_1^{(1)},\dots,f_n^{(1)})$ to $(e_1^{(2)},\dots,e_n^{(2)},f_1^{(2)},\dots,f_n^{(2)})$,
to the effect that $\varphi(\calL_1)=\calL_2$, $\varphi(\calL'_1)=\calL'_2$ and $\varphi$ takes $\mathbf{B}_1$ to $\mathbf{B}_2$.
It is then clear that $\varphi \calD_{\calL_1,\calL'_1,\mathbf{B}_1} \varphi^{-1}=\calD_{\calL_2,\calL'_2,\mathbf{B}_2}$.

\begin{theo}
Let $\F$ be a Motzkin-Taussky field and $n \geq 1$ be a positive integer.
Let $(V,s)$ be a symplectic vector space over $\F$ with dimension $2n$.
Then:
\begin{enumerate}[(a)]
\item The greatest possible dimension for a diagonalisable linear subspace of $\calA_s$ is~$n$.
\item All the maximal diagonalisable linear subspaces of $\calA_s$ have dimension $n$.
\item The maximal diagonalisable linear subspaces of $\calA_s$ form a single orbit under the action of $\Sp(s)$.
\end{enumerate}
\end{theo}

\begin{proof}
Let $S$ be a diagonalisable linear subspace of $\calA_s$.

We start by proving by induction on $n$ that there exists a pair $(\calL,\calL')$ of transverse Lagrangians that are $S$-invariant
(i.e., invariant under all the elements of $S$).
This is obvious if all the elements of $S$ are scalar multiples of the identity.
Assume now that there exists $u_0 \in S \setminus \F \id_V$, and let $\lambda$ be an eigenvalue of $u_0$.
Since $u_0-\lambda \id_V$ is $s$-selfadjoint we find that $\Ker(u_0-\lambda \id_V)=(\im(u_0-\lambda \id_V))^{\bot_s}$.
Since $u_0$ is diagonalisable, $V':=\Ker(u_0-\lambda \id_V)$ and $V'':=\im(u_0-\lambda \id_V)$
are complementary subspaces in $V$, and as they are $s$-orthogonal we deduce that both are $s$-regular.
Hence $s$ induces respective symplectic forms $s'$ and $s''$ on $V'$ and $V''$.

Since $\F$ is a Motzkin-Taussky field, all the elements of $S$
commute with $u_0$, and hence they leave $V'$ and $V''$ invariant,
and obviously the induced endomorphisms of $V'$ and $V''$ are $s'$-alternating and $s''$-alternating, respectively.
Denote by $S'$ (respectively, by $S''$) the space of all the endomorphisms of $V'$ (respectively, of $V''$) induced by the elements of $S$,
and note that both $S'$ and $S''$ are diagonalisable.
Since $u_0 \neq \lambda \id_V$, we have $0<\dim V'<2n$ and $0<\dim V''<2n$.
Hence by induction there are transverse Lagrangians $\calL'_1$ and $\calL'_2$ of $(V',s')$
(respectively, transverse Lagrangians $\calL''_1$ and $\calL''_2$ of $(V'',s'')$)
that are $S'$-invariant (respectively, $S''$-invariant).
It is then clear that $\calL_1:=\calL'_1 \oplus \calL''_1$ and $\calL_2:=\calL'_2 \oplus \calL''_2$ are transverse Lagrangians of $(V,s)$
that are $S$-invariant. This completes the inductive proof of our first step.

Now, take two transverse Lagrangians $\calL$ and $\calL'$ of $(V,s)$ that are invariant under all the elements of $S$.
Denote by $S_0 \subseteq \End(\calL)$ the linear subspace obtained by taking all the endomorphisms of $\calL$ induced by the elements of $S$.
Then $S_0$ is a diagonalisable linear subspace, and since $\F$ is a Motzkin-Taussky field we obtain a basis $\bfB$ of $\calL$
in which every element is a common eigenvector for the elements of $S_0$. Hence $S \subseteq \calD_{\calL,\calL',\bfB}$.
In particular $\dim S \leq n$. Moreover, if $S$ is maximal then $S=\calD_{\calL,\calL',\bfB}$, in particular $\dim S=n$,
and $S$ belongs to the orbit of the spaces of type $\calD_{\calL_1,\calL'_1,\bfB_1}$ under the action of $\Sp(s)$.
This singlehandedly proves points (b) and (c).
\end{proof}

\end{document}